\documentclass[12pt]{amsart}

\usepackage{amssymb, amsmath, amscd, newlfont, bbm, booktabs}
\usepackage[foot]{amsaddr}

\usepackage{hyperref} 
\hypersetup{
	colorlinks=true,        
	linkcolor={black},  
	citecolor={black},
	urlcolor={black}     
}
\usepackage{enumitem}
\usepackage{tikz-cd}
\usepackage{cite, mathtools}

\newcommand{\spacedcdot}{{\,\cdot\,}}

\newcommand{\C}{{\mathbb{C}}}
\newcommand{\R}{{\mathbb{R}}}
\newcommand{\Z}{{\mathbb{Z}}}

\newcommand{\diag}{{\mathrm{diag}}}

\newcommand{\GL}{{\mathrm{GL}}}

\newcommand{\Sp}{{\mathrm{Sp}}}

\newcommand{\SL}{{\mathrm{SL}}}
\newcommand{\U}{{\mathrm{U}}}

\DeclareMathOperator{\vol}{{\mathrm{vol}}}
\DeclareMathOperator{\artanh}{{\mathrm{artanh}}}

\DeclareMathOperator*{\esssup}{{\mathrm{ess\,sup}}}

\newcommand{\calH}{{\mathcal{H}}}

\usepackage[mathscr]{eucal}

\providecommand{\abs}[1]{\left\lvert#1\right\rvert}
\providecommand{\norm}[1]{\left\lVert#1\right\rVert}
\providecommand{\scal}[2]{\left<#1,#2\right>}

\newtheorem{theorem}{Theorem}[section]
\newtheorem{lemma}[theorem]{Lemma}
\newtheorem{proposition}[theorem]{Proposition}
\newtheorem{corollary}[theorem]{Corollary}

\theoremstyle{definition}

\theoremstyle{remark}
\newtheorem{remark}[theorem]{Remark}
\newtheorem*{remark*}{Remark}

\newtheoremstyle{named}{}{}{\itshape}{}{\bfseries}{.}{.5em}{#1 \thmnote{#3}}
\theoremstyle{named}

\numberwithin{equation}{section}

\title[Relative $ L^1 $-norm of Poincar\'e series]{A lower bound on the relative $ L^1 $-norm of Poincaré series}

\author{Sonja \v Zunar Ko\v zi\'c}

\address{University of Zagreb --
	Faculty of Geodesy,
	Ka\v ci\'ceva 26,
	10000 Zagreb,
	Croatia}
\email{szunar@geof.hr}

\thanks{This work was supported by the European Union -- NextGenerationEU through the National Recovery and Resilience Plan 2021--2026, under the institutional research project Modular-FUN of the University of Zagreb -- Faculty of Geodesy}

\begin{document}

\begin{abstract}
	In this paper, we adapt methods from Mui\'c's theory of integral non-vanishing criteria for Poincar\'e series to establish a lower bound on the relative $ L^1 $-norm of a Poincar\'e series constructed from a vector-valued $ L^1 $-function $ \varphi $ on a unimodular locally compact Hausdorff group $ G $. In the case when $ G=\Sp_{2n}(\R) $, we transfer this bound to the context of Poincar\'e series on the Siegel upper half-space $ \calH_n $ in a classical way, deducing results on the classical Poincar\'e series and on Siegel cusp forms given by Poincar\'e series of polynomial type.
\end{abstract}

\maketitle

\section{Introduction}

Let $ G $ be a unimodular, second-countable, locally compact Hausdorff group, and let $ \Lambda $ and $ \Gamma $ be discrete subgroups of $ G $ such that $ \Lambda\subseteq\Gamma $. Let $ V $ be a finite-dimensional complex Banach space. Given $ \varphi\in L^1(\Lambda\backslash G,V)\setminus\left\{0\right\} $, the Poincar\'e series
\[ \left(P_{\Lambda\backslash\Gamma} \varphi\right)(g)=\sum_{\gamma\in\Lambda\backslash\Gamma}\varphi(\gamma g) \]
converges absolutely almost everywhere on $ G $ and defines an element of $ L^1(\Gamma\backslash G,V) $. For appropriate choices of $ G $ and $ \Gamma $, such series are an important tool for constructing automorphic forms on $ \Gamma\backslash G $ (see, e.g., \cite[\S5]{baily_borel66}). Consequently, they are of great importance in number theory and in harmonic analysis on $ \Gamma\backslash G $.

Studying certain basic properties of a given Poincar\'e series $ P_{\Lambda\backslash\Gamma}\varphi $, such as deciding whether it vanishes identically, is often highly non-trivial. One approach to establishing non-vanishing is given by the theory of integral non-vanishing criteria for Poincar\'e series, developed by G.\ Mui\'c in \cite{muic09} in the scalar-valued setting and subsequently extended to the vector-valued setting in \cite{zunar21}. In this paper, we adapt the techniques from this theory to study the $ L^p $-norms of Poincar\'e series, which are of considerable interest in contemporary research. Indeed, for various families of cuspidal automorphic and modular forms, the behaviour of $ L^p $-norms has been widely investigated by numerous researchers and a variety of methods, especially in recent years \cite{blomer_holowinsky10, humphries_khan25, marshall16, saha17}.

Our main result is the following theorem, giving a lower bound on the relative $ L^1 $-norm of the Poincar\'e series $ P_{\Lambda\backslash\Gamma}\varphi $,
\[ \frac{\norm{P_{\Lambda\backslash\Gamma}\varphi}_{L^1(\Gamma\backslash G,V)}}{\norm\varphi_{L^1(\Lambda\backslash G,V)}}, \]
which is known to take values in $ [0,1] $ (see \eqref{eq:a004}).

\begin{theorem}\label{thm:a009a}
	Let $ G $ be a unimodular, second-countable, locally compact Hausdorff group, and let $ dg $ be a Haar measure on $ G $. Let $ \Lambda $ and $ \Gamma $ be discrete subgroups of $ G $ such that $ \Lambda\subseteq\Gamma $. Let $ C $ be a Borel measurable subset of $ G $ such that
		\[ CC^{-1}\cap\Gamma\subseteq\Lambda. \]
	Let $ V $ be a finite-dimensional complex Banach space, and let $ \varphi\in L^1(\Lambda\backslash G,V)\setminus\left\{0\right\} $. 
	Then, denoting by $ (\Lambda C)^c $ the complement of the set $ \Lambda C $ in $ G $, we have
	\[ 	\frac{\norm{P_{\Lambda\backslash\Gamma}\varphi}_{L^1(\Gamma\backslash G,V)}}{\norm\varphi_{L^1(\Lambda\backslash G,V)}}\geq 1-2\cdot\frac{\int_{\Lambda\backslash(\Lambda C)^c}\norm{\varphi(g)}_V\,dg}{\norm\varphi_{L^1(\Lambda\backslash G,V)}}.  \]
\end{theorem}

As a corollary of Theorem \ref{thm:a009a}, for every $ p\in\R_{\geq1}\cup\left\{\infty\right\} $, we obtain the following lower bound on the $ L^p $-norm of the Poincar\'e series $ P_{\Lambda\backslash\Gamma}\varphi $.

\begin{corollary}\label{cor:a010a}
	Let $ G $, $ dg $, $ \Lambda $, $ \Gamma $, $ C $, and $ V $ be as in Theorem \ref{thm:a009a}. Suppose that $ \vol(\Gamma\backslash G)<\infty $. Let $ p,q\in\R_{\geq1}\cup\left\{\infty\right\} $ be such that $ \frac1p+\frac1q=1 $. Let $ \varphi\in L^1(\Lambda\backslash G,V) $ be such that $ P_{\Lambda\backslash\Gamma}\varphi\in L^p(\Gamma\backslash G,V) $. Then, we have
		\[ \norm{P_{\Lambda\backslash\Gamma}\varphi}_{L^p(\Gamma\backslash G,V)}\geq\vol(\Gamma\backslash G)^{-\frac1q}\left(\int_{\Lambda\backslash\Lambda C}\norm{\varphi(g)}_V\,dg-\int_{\Lambda\backslash(\Lambda C)^c}\norm{\varphi(g)}_V\,dg\right).  \]
\end{corollary}

In Sections~\ref{sec:a070} and \ref{sec:a071}, we turn our attention to the case when $ G=\Sp_{2n}(\R) $ and, by applying the inverse of the classical lift of Siegel cusp forms to cuspidal automorphic forms on $ \Sp_{2n}(\R) $ (see \eqref{eq:a047}; cf.\ \cite[\S4]{weissauer83}), prove analogous estimates for the standardly defined Poincar\'e series on the Siegel upper half-space $ \calH_n $. 

In Sections~\ref{sec:a200} and \ref{sec:a201}, we apply the results of Section~\ref{sec:a071} to the following two families of (Siegel) cusp forms:
\begin{enumerate}
	\item A family of Siegel cusp forms on $ \calH_n $ given by Poincar\'e series of polynomial type that was studied in \cite{zunar25a}. These Siegel cusp forms correspond, via the classical lift, to Poincar\'e series of certain $ K $-finite matrix coefficients of integrable antiholomorphic discrete series representations of $ \Sp_{2n}(\R) $. The representation-theoretic terminology used here is standard; see, e.g., \cite{knapp86} and \cite{warner72}.
	\item The family of classical Poincar\'e series, which are certain holomorphic cusp forms on the upper half-plane $ \calH_1 $ defined by Poincar\'e series of exponential type. The classical Poincar\'e series are famous for encoding the Fourier coefficients of holomorphic cusp forms via the Riesz representation theorem (see \eqref{eq:a600}).
\end{enumerate}
We provide illustrative numerical evaluations of the obtained lower bounds, computed using Wolfram Mathematica 14.3 \cite{wolfram25}; the code can be found in \cite{zunar26}.\bigskip

\noindent\textit{Notation.} Throughout the paper, given a set $ S $, we denote by $ \mathrm{id}_S $ the identity map on $ S $. Given a Banach space $ E $, we write $ \norm\spacedcdot_E $ for its norm. Given a topological space $ S $, we denote by $ C_c(S) $ the space of compactly supported, continuous functions $ S\to\C $. Let $ i\in\C $ be the imaginary unit. Given a matrix $ z=x+iy\in M_n(\C) $ with $ x,y\in M_n(\R) $, we write $ \Re(z)=x $ and $ \Im(z)=y $ and denote by $ z^\top $ the transpose of $ z $.
 
\section{Estimates for Poincar\'e series on locally compact Hausdorff groups}\label{sec:a038}

Let $ G $ be a unimodular, second-countable, locally compact Hausdorff group, and let $ dg $ be a Haar measure on $ G $. Given a discrete subgroup $ \Gamma $ of $ G $, we equip the quotient space $ \Gamma\backslash G $ with the unique right-$ G $-invariant Radon measure such that
\[ \int_{\Gamma\backslash G}\sum_{\gamma\in\Gamma}\varphi(\gamma g)\,dg=\int_G \varphi(g)\,dg,\quad\varphi\in C_c(G) \]
(see, e.g., \cite[\S2.6]{folland16}). If $ \Lambda $ is a subgroup of $ \Gamma $, then we have
\[ \int_{\Gamma\backslash G}\sum_{\gamma\in\Lambda\backslash\Gamma}\varphi(\gamma g)\,dg=\int_{\Lambda\backslash G} \varphi(g)\,dg,\quad\varphi\in C_c(\Lambda\backslash G). \]

Let $ V $ be a finite-dimensional complex Banach space. Given $ p\in\R_{\geq1} $, let $ L^p(\Gamma\backslash G,V) $ (resp., $ L^\infty(\Gamma\backslash G,V) $) denote the Banach space of equivalence classes (under equality almost everywhere) of measurable functions $ \varphi:\Gamma\backslash G\to V $ such that the function $ \norm{\varphi(\spacedcdot)}_V:\Gamma\backslash G\to\R $ is $ p $-integrable (resp., essentially bounded).
The Banach space norm on $ L^p(\Gamma\backslash G,V) $ is given by
\[ \norm\varphi_{L^p(\Gamma\backslash G,V)}=\left(\int_{\Gamma\backslash G}\norm{\varphi(g)}_V^p\,dg\right)^{\frac1p},\quad\varphi\in L^p(\Gamma\backslash G,V), \]
whereas the Banach space norm on $ L^\infty(\Gamma\backslash G,V) $ is given by
\[ \norm\varphi_{L^\infty(\Gamma\backslash G,V)}=\esssup_{g\in\Gamma\backslash G}\norm{\varphi(g)}_V,\quad \varphi\in L^\infty(\Gamma\backslash G,V). \]
The Banach spaces $ L^p(G,V) $ and $ L^\infty(G,V) $ are defined analogously. 

Let $ \Lambda $ be a subgroup of $ \Gamma $. For every $ \varphi\in L^1(\Lambda\backslash G,V) $, the Poincaré series
\begin{equation}\label{eq:a030}
	\left(P_{\Lambda\backslash\Gamma}\varphi\right)(g)=\sum_{\gamma\in\Lambda\backslash\Gamma}\varphi(\gamma g)
\end{equation}
converges absolutely almost everywhere on $ G $ and defines an element of $ L^1(\Gamma\backslash G,V) $. Moreover, we have the well-known estimate
\begin{equation}\label{eq:a004}
	\begin{aligned}\norm{P_{\Lambda\backslash\Gamma}\varphi}_{L^1(\Gamma\backslash G,V)}&=\int_{\Gamma\backslash G}\norm{\sum_{\gamma\in\Lambda\backslash\Gamma}\varphi(\gamma g)}_V\,dg
		\leq\int_{\Gamma\backslash G}\sum_{\gamma\in\Lambda\backslash\Gamma}\norm{\varphi(\gamma g)}_V\,dg\\
		&=\int_{\Lambda\backslash G}\norm{\varphi(g)}_V\,dg
		=\norm\varphi_{L^1(\Lambda\backslash G,V)}, 
	\end{aligned}
\end{equation}
where equality holds if $ \varphi(\Lambda\backslash G)\subseteq\R_{\geq0}v $ for some $ v\in V $. 

We recall that, given complex normed spaces $ E\neq0 $ and $ F $, the operator norm $ \norm{A}_{\text{op}} $ of a linear operator $ A:E\to F $ is given by
\[ \norm{A}_{\text{op}}=\sup_{v\in E\setminus\left\{0\right\}}\frac{\norm{Av}_F}{\norm{v}_E}. \]
Our preceding observation implies that if $ V\neq0 $, then the operator norm $ \norm{P_{\Lambda\backslash\Gamma}}_{\text{op}} $ of the Poincar\'e series operator $ P_{\Lambda\backslash\Gamma}:L^1(\Lambda\backslash G,V)\to L^1(\Gamma\backslash G,V) $, given by
\[ \norm{P_{\Lambda\backslash\Gamma}}_{\text{op}}=\sup_{\varphi\in L^1(\Lambda\backslash G,V)\setminus\left\{0\right\}}\frac{\norm{P_{\Lambda\backslash\Gamma}\varphi}_{L^1(\Gamma\backslash G,V)}}{\norm{\varphi}_{L^1(\Lambda\backslash G,V)}}, \]
equals $ 1 $. 

The main result of this paper, Theorem \ref{thm:a009a}, provides a lower bound on the relative $ L^1 $-norm 
\[ \frac{\norm{P_{\Lambda\backslash\Gamma}\varphi}_{L^1(\Gamma\backslash G,V)}}{\norm\varphi_{L^1(\Lambda\backslash G,V)}} \]
of the Poincar\'e series $ P_{\Lambda\backslash\Gamma}\varphi $, where $ \varphi\in L^1(\Lambda\backslash G,V)\setminus\left\{0\right\} $. For the reader's convenience, we restate it here as Theorem \ref{thm:a009}.

\begin{theorem}\label{thm:a009}
	Let $ G $ be a unimodular, second-countable, locally compact Hausdorff group, and let $ dg $ be a Haar measure on $ G $. Let $ \Lambda $ and $ \Gamma $ be discrete subgroups of $ G $ such that $ \Lambda\subseteq\Gamma $. Let $ C $ be a Borel measurable subset of $ G $ such that
	\begin{equation}\label{eq:a001}
		CC^{-1}\cap\Gamma\subseteq\Lambda.
	\end{equation} 
	Let $ V $ be a finite-dimensional complex Banach space, and let $ \varphi\in L^1(\Lambda\backslash G,V)\setminus\left\{0\right\} $. 
	Then, denoting by $ (\Lambda C)^c $ the complement of the set $ \Lambda C $ in $ G $, we have
		\begin{equation}\label{eq:a003}
			\frac{\norm{P_{\Lambda\backslash\Gamma}\varphi}_{L^1(\Gamma\backslash G,V)}}{\norm\varphi_{L^1(\Lambda\backslash G,V)}}\geq 1-2\cdot\frac{\int_{\Lambda\backslash(\Lambda C)^c}\norm{\varphi(g)}_V\,dg}{\norm\varphi_{L^1(\Lambda\backslash G,V)}}. 
		\end{equation}
\end{theorem}

\begin{proof}
	We follow the idea of proof of the version \cite[Theorem 1]{zunar20} of Mui\'c's integral non-vanishing criterion \cite[Theorem 4.1]{muic09} for Poincar\'e series. 
	
	Given a set $ S\subseteq\Lambda\backslash G $, let $ \mathbf1_S:\Lambda\backslash G\to\C $ be the indicator function of $ S $. As explained in detail in \cite[proof of Theorem 1]{zunar20}, the assumption \eqref{eq:a001} implies that for every $ g\in G $, we have
	\begin{equation}\label{eq:a002}
		\#\left\{\gamma\in\Lambda\backslash\Gamma:\mathbf1_{\Lambda\backslash\Lambda C}(\gamma g)\neq0\right\}\leq1.
	\end{equation}
	Hence, we have
	\begin{equation}\label{eq:a005}
		\begin{aligned}
		\norm{P_{\Lambda\backslash\Gamma}(\mathbf1_{\Lambda\backslash\Lambda C}\cdot\varphi)}_{L^1(\Gamma\backslash G,V)}
		&\overset{\phantom{\eqref{eq:a002}}}=\int_{\Gamma\backslash G}\norm{\sum_{\gamma\in\Lambda\backslash\Gamma}\mathbf1_{\Lambda\backslash\Lambda C}(\gamma g)\,\varphi(\gamma g)}_V\,dg\\
		&\overset{\eqref{eq:a002}}=\int_{\Gamma\backslash G}\sum_{\gamma\in\Lambda\backslash\Gamma}\mathbf1_{\Lambda\backslash\Lambda C}(\gamma g)\,\norm{\varphi(\gamma g)}_V\,dg\\
		&\overset{\phantom{\eqref{eq:a002}}}=\int_{\Lambda\backslash G}\mathbf1_{\Lambda\backslash\Lambda C}(g)\,\norm{\varphi(g)}_V\,dg\\
		&\overset{\phantom{\eqref{eq:a002}}}=\int_{\Lambda\backslash\Lambda C}\norm{\varphi(g)}_V\,dg.
	\end{aligned} 
	\end{equation}
	On the other hand, we have
	\begin{equation}\label{eq:a006}
		\norm{P_{\Lambda\backslash\Gamma}(\mathbf1_{\Lambda\backslash(\Lambda C)^c}\cdot\varphi)}_{L^1(\Gamma\backslash G,V)}
	\overset{\eqref{eq:a004}}\leq\norm{\mathbf1_{\Lambda\backslash(\Lambda C)^c}\cdot\varphi}_{L^1(\Lambda\backslash G,V)}
	=\int_{\Lambda\backslash(\Lambda C)^c}\norm{\varphi(g)}_V\,dg.
	\end{equation}
	Thus, we obtain
	\begin{equation}\label{eq:a011}
		\begin{aligned}
			\norm{P_{\Lambda\backslash\Gamma}\varphi}_{L^1(\Gamma\backslash G,V)}
				&\underset{\phantom{\eqref{eq:a006}}}=\norm{P_{\Lambda\backslash\Gamma}(\mathbf1_{\Lambda\backslash\Lambda C}\cdot\varphi)+P_{\Lambda\backslash\Gamma}(\mathbf1_{\Lambda\backslash (\Lambda C)^c}\cdot\varphi)}_{L^1(\Gamma\backslash G,V)}\\
				&\underset{\phantom{\eqref{eq:a006}}}\geq\norm{P_{\Lambda\backslash\Gamma}(\mathbf1_{\Lambda\backslash\Lambda C}\cdot \varphi)}_{L^1(\Gamma\backslash G,V)}-\norm{P_{\Lambda\backslash\Gamma}(\mathbf1_{\Lambda\backslash(\Lambda C)^c}\cdot\varphi)}_{L^1(\Gamma\backslash G,V)}\\
				&\underset{\eqref{eq:a006}}{\overset{\eqref{eq:a005}}\geq}\int_{\Lambda\backslash\Lambda C}\norm{\varphi(g)}_V\,dg-\int_{\Lambda\backslash(\Lambda C)^c}\norm{\varphi(g)}_V\,dg\\
				&\underset{\phantom{\eqref{eq:a006}}}=\norm\varphi_{L^1(\Lambda\backslash G,V)}-2\int_{\Lambda\backslash(\Lambda C)^c}\norm{\varphi(g)}_V\,dg.
			\end{aligned}
	\end{equation}
	Dividing this estimate by $ \norm\varphi_{L^1(\Lambda\backslash G,V)} $, we obtain \eqref{eq:a003}.
\end{proof}

\begin{remark}
	\begin{enumerate}[label=\textup{(\roman*)}]
		\item Since the left-hand side of estimate \eqref{eq:a003} is obviously nonnegative, the estimate is only of interest when its right-hand side is strictly positive, i.e., by the last equality in \eqref{eq:a011}, when we have
		\begin{equation}\label{eq:a007}
			\int_{\Lambda\backslash\Lambda C}\norm{\varphi(g)}_V\,dg>\int_{\Lambda\backslash(\Lambda C)^c}\norm{\varphi(g)}_V\,dg.
		\end{equation}
		\item By all but the final equality in \eqref{eq:a011}, the inequality \eqref{eq:a007} presents, when combined with the remaining assumptions of Theorem \ref{thm:a009}, a sufficient condition for $ \norm{P_{\Lambda\backslash\Gamma}\varphi}_{L^1(\Gamma\backslash G,V)} $  to be strictly positive, i.e., for $ P_{\Lambda\backslash\Gamma}\varphi $ not to vanish identically. This is exactly the content of (the vector-valued, $ \Lambda $-relative version of) Mui\'c's integral non-vanishing criterion \cite[Theorem 4.1]{muic09}.
	\end{enumerate}
\end{remark}

	In the theory of automorphic forms, many prominent examples of cuspidal automorphic forms are given by Poincar\'e series of the form \eqref{eq:a030} that belong to
	\[ L^1(\Gamma\backslash G,V)\cap L^\infty(\Gamma\backslash G,V)=\bigcap_{p\in\R_{\geq1}\cup\left\{\infty\right\}} L^p(\Gamma\backslash G,V). \]
	Examples of such scalar-valued cuspidal automorphic forms are the Poincar\'e series on $ \SL_2(\R) $ studied in \cite[Lemma 3-1]{muic10}. Their vector-valued analogues were studied in \cite{zunar25a}, arising as classical lifts of the vector-valued Siegel Poincar\'e series of polynomial type considered in \cite[Theorem 1.1]{zunar25a}. Corollary \ref{cor:a010a}, which we restate below, for the reader's convenience, as Corollary \ref{cor:a010}, provides a lower bound on the $ L^p $-norm of such Poincar\'e series.

\begin{corollary}\label{cor:a010}
	Let $ G $ be a unimodular, second-countable, locally compact Hausdorff group, and let $ dg $ be a Haar measure on $ G $. Let $ \Lambda $ and $ \Gamma $ be discrete subgroups of $ G $ such that $ \Lambda\subseteq\Gamma $ and $ \vol(\Gamma\backslash G)<\infty $. Let $ C $ be a Borel measurable subset of $ G $ such that \[ CC^{-1}\cap\Gamma\subseteq\Lambda. \] Let $ p,q\in\R_{\geq1}\cup\left\{\infty\right\} $ be such that $ \frac1p+\frac1q=1 $, and
	let $ V $ be a finite-dimensional complex Banach space. Let $ \varphi\in L^1(\Lambda\backslash G,V) $ be such that $ P_{\Lambda\backslash\Gamma}\varphi\in L^p(\Gamma\backslash G,V) $. Then, we have
	\begin{equation}\label{eq:a012}
		\norm{P_{\Lambda\backslash\Gamma}\varphi}_{L^p(\Gamma\backslash G,V)}\geq\vol(\Gamma\backslash G)^{-\frac1q}\left(\int_{\Lambda\backslash\Lambda C}\norm{\varphi(g)}_V\,dg-\int_{\Lambda\backslash(\Lambda C)^c}\norm{\varphi(g)}_V\,dg\right). 
	\end{equation}
\end{corollary}

\begin{proof}
	Following the proof of Theorem \ref{thm:a009} up to the penultimate line of \eqref{eq:a011}, we have
	\begin{equation}\label{eq:a013}
		\norm{P_{\Lambda\backslash\Gamma}\varphi}_{L^1(\Gamma\backslash G,V)}\geq\int_{\Lambda\backslash\Lambda C}\norm{\varphi(g)}_V\,dg-\int_{\Lambda\backslash(\Lambda C)^c}\norm{\varphi(g)}_V\,dg. 
	\end{equation}
	The inequality \eqref{eq:a012} follows by applying to the left-hand side of \eqref{eq:a013} the estimate 
	\[ \begin{aligned}
		\norm\phi_{L^1(\Gamma\backslash G,V)}\leq\vol(\Gamma\backslash G)^{\frac1q}\,\norm\phi_{L^p(\Gamma\backslash G,V)},\quad \phi\in L^p(\Gamma\backslash G,V),
	\end{aligned}  \]
	which holds by H\"older's inequality.
\end{proof}

\section{Poincar\'e series on the Siegel upper half-space}\label{sec:a070}

Following the notation of \cite{zunar25a} and \cite[\S3]{zunar25b}, let $ n\in\Z_{>0} $ and $ \omega=(\omega_1,\ldots,\omega_n)\in\Z^n $ with $ \omega_1\geq\ldots\geq\omega_n\geq0 $. Let $ (\rho,V) $ be an irreducible polynomial representation of $ \GL_n(\C) $ of highest weight $ \omega $. Thus, $ (\rho,V) $ is the up to equivalence unique irreducible polynomial representation of $ \GL_n(\C) $ such that there exists $ v_0\in V\setminus\left\{0\right\} $ such that
\[ \rho(g)v_0=\left(\prod_{r=1}^ng_{r,r}^{\omega_r}\right)v_0 \]
for all upper-triangular matrices $ g\in\GL_n(\C) $.
We equip $ V $ with a Hermitian inner product  $ \scal\spacedcdot\spacedcdot_V $ with respect to which the restriction $ \rho\big|_{\U(n)} $ is unitary and denote by $ \norm\spacedcdot_V $ the corresponding Hilbert space norm on $ V $.

Let $ J_n=\begin{pmatrix}&I_n\\
-I_n\end{pmatrix}\in\GL_{2n}(\C) $, where $ I_n\in M_n(\C) $ is the identity matrix. The group 
\[ \Sp_{2n}(\R)=\left\{g\in\GL_{2n}(\R):g^\top J_ng=J_n\right\} \]
acts on the left on the Siegel upper half-space
\[ \mathcal H_n=\left\{z\in M_n(\C):z^\top=z\text{ and }\Im(z)>0\right\} \]
by
\begin{equation}\label{eq:a014}
	g.z=(Az+B)(Cz+D)^{-1},\quad g=\begin{pmatrix}A&B\\C&D\end{pmatrix}\in\Sp_{2n}(\R),\ z\in\calH_n,
\end{equation}
and on the right on the space $ V^{\calH_n} $ of functions $ \calH_n\to V $ by
\begin{equation}\label{eq:a031}
	\left(f\big|_\rho g\right)(z)=\rho(Cz+D)^{-1}f(g.z),\quad f\in V^{\calH_n},\ g=\begin{pmatrix}A&B\\C&D\end{pmatrix}\in\Sp_{2n}(\R),\ z\in\calH_n.
\end{equation}

 The stabilizer of $ iI_n $ under the action \eqref{eq:a014} is the maximal compact subgroup 
\[ K=\Sp_{2n}(\R)\cap\U(2n)=\left\{k_{A+iB}\coloneqq\begin{pmatrix}A&B\\-B&A\end{pmatrix}\in M_{2n}(\R):A+iB\in\U(n)\right\} \]
of $ \Sp_{2n}(\R) $.
Every $ g\in\Sp_{2n}(\R) $ admits a unique factorization in $ \Sp_{2n}(\R) $ of the form
\begin{equation}\label{eq:a016}
	g=\begin{pmatrix}I_n&x\\0&I_n\end{pmatrix}\begin{pmatrix}y^{\frac12}&0\\0&y^{-\frac12}\end{pmatrix}k,
\end{equation}
where $ k\in K $ and $ x+iy=g.(iI_n) $. The factorization \eqref{eq:a016} is a special case of the Iwasawa decomposition for connected semisimple Lie groups (see, e.g., \cite[Ch.\,VI, \S4]{knapp96}).

Let us denote the first two factors on the right-hand side of \eqref{eq:a016}, from left to right, by $ n_x $ and $ a_y $. 
Every function $ f:\calH_n\to V $ lifts to the function $ \Phi_\rho f:\Sp_{2n}(\R)\to V $,
\begin{equation}\label{eq:a047}
	\left(\Phi_\rho f\right)(g)=\left(f\big|_\rho g\right)(iI_n)=\rho\left(u^\top y^{\frac12}\right)f(x+iy),\quad g=n_xa_yk_u\in\Sp_{2n}(\R).
\end{equation}

\begin{lemma}
	Let $ f:\calH_n\to V $ and $ S\subseteq\calH_n $. Let
	 \begin{equation}\label{eq:a070}
	 	C=\left\{n_xa_yk:x+iy\in S,\ k\in K\right\}.
	 \end{equation}
	Let $ \mathbf1_S:\calH_n\to\C $ and $ \mathbf1_C:\Sp_{2n}(\R)\to\C $ be the indicator functions of the sets $ S $ and $ C $, respectively. 	Then, we have
	\begin{equation}\label{eq:a048}
		\Phi_\rho(\mathbf1_S\, f)=\mathbf1_C\,\Phi_\rho f.
	\end{equation}
\end{lemma}

\begin{proof}
	For every $ g=n_xa_yk_u\in\Sp_{2n}(\R) $, we have
	\[ \left(\Phi_\rho(\mathbf1_S\,f)\right)(g)\overset{\eqref{eq:a047}}=\mathbf1_S(x+iy)\left(\Phi_\rho f\right)(g)\overset{\eqref{eq:a070}}=\mathbf1_C(g)\left(\Phi_\rho f\right)(g).\qedhere \]
\end{proof}

We fix the following Haar measure on $ \Sp_{2n}(\R) $:
\[ \int_{\Sp_{2n}(\R)}\varphi(g)\,dg=\int_{\calH_n}\int_{\U(n)}\varphi(n_xa_yk_u)\,du\,d\mathsf v(x+iy),\quad \varphi\in C_c(\Sp_{2n}(\R)), \]
where $ du $ is the Haar measure on $ \U(n) $ such that $ \int_{\U(n)}du=1 $, and $ \mathsf v $ is the $ \Sp_{2n}(\R) $-invariant Radon measure on $ \calH_n $ given by 
\[ d\mathsf v(x+iy)=\det y^{-n-1}\prod_{1\leq r\leq s\leq n}dx_{r,s}\,dy_{r,s}. \]

Let $ \Gamma $ be a subgroup of $ \Sp_{2n}(\Z) $. Denoting
\[ \varepsilon_\Gamma=\abs{\Gamma\cap\left\{\pm I_{2n}\right\}}, \]
we have 
\begin{equation}\label{eq:025}
	\int_{\Gamma\backslash\Sp_{2n}(\R)}\varphi(g)\,dg=\varepsilon_\Gamma^{-1}\int_{\Gamma\backslash\calH_n}\int_{\U(n)}\varphi(n_xa_yk_u)\,du\,d\mathsf v(x+iy),\quad \varphi\in C_c(\Gamma\backslash\Sp_{2n}(\R)).
\end{equation}

Given $ p\in\R_{\geq1}\cup\left\{\infty\right\} $, let $ L_{\rho,\Gamma}^p(\calH_n,V) $ denote the Banach space of measurable functions $ f:\calH_n\to V $, modulo equality almost everywhere, that have the following two properties:
\begin{enumerate}[label=\textup{(\arabic*)}]
	\item $ f\big|_\rho\gamma=f $ for all $ \gamma\in\Gamma $.
	\item $ \norm f_{L_{\rho,\Gamma}^p(\calH_n,V)}<\infty $, where
	\begin{equation}\label{eq:a084}
		\norm f_{L_{\rho,\Gamma}^p(\calH_n,V)}=\begin{cases}
			\vphantom{\bigg|}\left(\varepsilon_\Gamma^{-1}\int_{\Gamma\backslash\calH_n}\norm{\rho\left(\Im(z)^{\frac12}\right)f(z)}_V^p\,d\mathsf v(z)\right)^{\frac1p},&\text{if }p\in\R_{\geq1}\\
			\vphantom{\bigg|}\displaystyle\esssup_{z\in\calH_n}\norm{\rho\left(\Im(z)^{\frac12}\right)f(z)}_V,&\text{if }p=\infty.
		\end{cases} 
	\end{equation}
\end{enumerate}
We write $ L_{\rho}^p(\calH_n,V)=L_{\rho,\left\{1_{\Sp_{2n}(\Z)}\right\}}^p(\calH_n,V) $. By \eqref{eq:025} and \eqref{eq:a047}, we have the following lemma.

\begin{lemma}\label{lem:a040}
	Let $ \Gamma $ be a subgroup of $ \Sp_{2n}(\Z) $. Let $ p\in\R_{\geq1}\cup\left\{\infty\right\} $. Then, the operator $ \Phi_\rho $ restricts to an isometry $ L_{\rho,\Gamma}^p(\calH_n,V)\to L^p(\Gamma\backslash\Sp_{2n}(\R),V) $.
\end{lemma}

Let $ \Lambda $ be a subgroup of $ \Gamma $. 
One of our main results, Theorem \ref{thm:a015} below, is a version of Theorem \ref{thm:a009a} for Poincar\'e series 
\begin{equation}\label{eq:a033}
	P_{\Lambda\backslash\Gamma,\rho}f=\sum_{\gamma\in\Lambda\backslash\Gamma}f\big|_\rho\gamma 
\end{equation}
with $ f\in L_{\rho,\Lambda}^1(\calH_n,V) $. Such Poincar\'e series are an important tool for constructing Siegel modular forms; see Proposition \ref{prop:a072} and \eqref{eq:a071} below. 

The following $ \Lambda $-relative version of \cite[Lemma 6.6]{zunar25a} is elementary.

\begin{lemma}\label{lem:a035}
	Let $ \Lambda $ and $ \Gamma $ be subgroups of $ \Sp_{2n}(\Z) $ such that $ \Lambda\subseteq\Gamma $. Let $ f:\calH_n\to V $ be such that 
	\[ f\big|_\rho\lambda=f,\quad\lambda\in\Lambda. \] 
	Then, the Poincar\'e series
	$ P_{\Lambda\backslash\Gamma,\rho}f $ given by \eqref{eq:a033} converges absolutely almost everywhere on $ \calH_n $ if and only if the series $ P_{\Lambda\backslash\Gamma}\Phi_\rho f $ converges absolutely almost everywhere on $ \Sp_{2n}(\R) $. Moreover, assuming convergence, we have
	\begin{equation}\label{eq:a039}
		\Phi_\rho P_{\Lambda\backslash\Gamma,\rho}f=P_{\Lambda\backslash\Gamma}\Phi_\rho f\quad\text{a.e.\ on }\Sp_{2n}(\R).
	\end{equation}
\end{lemma}

\begin{lemma}\label{lem:a034}
	Let $ \Lambda $ and $ \Gamma $ be subgroups of $ \Sp_{2n}(\Z) $ such that $ \Lambda\subseteq\Gamma $. Let $ f\in L_{\rho,\Lambda}^1(\calH_n,V) $. Then, we have the following:
	\begin{enumerate}[label=\textup{(\roman*)}]
		\item\label{lem:a034:1} The Poincar\'e series $ P_{\Lambda\backslash\Gamma,\rho}f $ converges absolutely almost everywhere on $ \calH_n $ and defines an element of $ L_{\rho,\Gamma}^1(\calH_n,V) $.
		\item\label{lem:a034:2} The Poincar\'e series $ P_{\Lambda\backslash\Gamma}\Phi_\rho f $ converges absolutely almost everywhere on $ \Sp_{2n}(\R) $ and defines an element of $ L^1(\Gamma\backslash\Sp_{2n}(\R),V) $.
		\item\label{lem:a034:3}
			$ \norm{P_{\Lambda\backslash\Gamma,\rho}f}_{L_{\rho,\Gamma}^1(\calH_n,V)}=\norm{P_{\Lambda\backslash\Gamma}\Phi_\rho f}_{L^1(\Gamma\backslash\Sp_{2n}(\R),V)}. $
		\item\label{lem:a034:4} 
			$ \norm{P_{\Lambda\backslash\Gamma,\rho}f}_{L_{\rho,\Gamma}^1(\calH_n,V)}\leq\norm{f}_{L_{\rho,\Lambda}^1(\calH_n,V)}. $
	\end{enumerate}
\end{lemma}

\begin{proof}
	By Lemma \ref{lem:a040}, we have that $ \Phi_\rho f\in L^1(\Lambda\backslash\Sp_{2n}(\R),V) $, hence \ref{lem:a034:2} follows from the elementary facts on Poincar\'e series \eqref{eq:a030} recalled in Section~\ref{sec:a038}. The claim \ref{lem:a034:1} follows from \ref{lem:a034:2} by Lemma \ref{lem:a035}. To prove \ref{lem:a034:3}, it suffices to note that
	\[ \norm{P_{\Lambda\backslash\Gamma,\rho}f}_{L_{\rho,\Gamma}^1(\calH_n,V)}\overset{\text{Lem.\,\ref{lem:a040}}}=\norm{\Phi_\rho P_{\Lambda\backslash\Gamma,\rho}f}_{L^1(\Gamma\backslash\Sp_{2n}(\R),V)}
	\overset{\eqref{eq:a039}}=\norm{P_{\Lambda\backslash\Gamma}\Phi_\rho f}_{L^1(\Gamma\backslash\Sp_{2n}(\R),V)}. \]
	Finally, the inequality \ref{lem:a034:4} holds since we have
	\[ \begin{aligned}
		\norm{P_{\Lambda\backslash\Gamma,\rho}f}_{L_{\rho,\Gamma}^1(\calH_n,V)}&\underset{\phantom{\text{Lem.\,\ref{lem:a040}}}}{\overset{\ref{lem:a034:3}}=}\norm{P_{\Lambda\backslash\Gamma}\Phi_\rho f}_{L^1(\Gamma\backslash\Sp_{2n}(\R),V)}\overset{\eqref{eq:a004}}
		\leq\norm{\Phi_\rho f}_{L^1(\Lambda\backslash\Sp_{2n}(\R),V)}\\
		&\overset{\text{Lem.\,\ref{lem:a040}}}=\norm{f}_{L_{\rho,\Lambda}^1(\calH_n,V)}.\qedhere
	\end{aligned} \]
\end{proof}

Since $ -I_n $ is central in $ \GL_n(\C) $, Schur's lemma implies that $ \rho(-I_n) $ is a scalar operator (see, e.g., \cite[Corollary 4.30]{hall15}). As $ \rho(-I_n)^2=\rho(I_n)=\mathrm{id}_V $, it follows that $ \rho(-I_n)\in\left\{\mathrm{id}_V,-\mathrm{id}_V\right\} $.

\begin{lemma}
	Let $ \Lambda $ and $ \Gamma $ be subgroups of $ \Sp_{2n}(\Z) $ such that $ \Lambda\subseteq\Gamma $. Suppose that $ -I_{2n}\in\Gamma $ and $ \rho(-I_n)=-\mathrm{id}_V $. Then, for every $ f\in L_{\rho,\Lambda}^1(\calH_n,V) $, we have that $ P_{\Lambda\backslash\Gamma,\rho}f=0 $.
\end{lemma}

\begin{proof}
	Let $ f\in L_{\rho,\Lambda}^1(\calH_n,V) $. Then, $ P_{\Lambda\backslash\Gamma,\rho}f\in L_{\rho,\Gamma}^1(\calH_n,V) $ by Lemma \ref{lem:a034}\ref{lem:a034:1}. But we have $ L_{\rho,\Gamma}^1(\calH_n,V)=0 $ since every $ \phi\in L_{\rho,\Gamma}^1(\calH_n,V) $ satisfies
	\[ \phi=\phi\big|_\rho(-I_{2n})\overset{\eqref{eq:a031}}=\rho(-I_n)\phi=-\phi,  \]
	where the first and last equality hold, respectively, since $ -I_{2n}\in\Gamma $ and $ \rho(-I_n)=-\mathrm{id}_V $. It follows that $ P_{\Lambda\backslash\Gamma,\rho}f=0 $.
\end{proof}

\section{Estimates for Poincar\'e series on the Siegel upper half-space}\label{sec:a071}

In this section, we retain the notation and assumptions of Section~\ref{sec:a070} and prove analogues of Theorem \ref{thm:a009a} and Corollary \ref{cor:a010a} for Poincaré series on the Siegel upper half-space, namely Theorem \ref{thm:a015} and Corollary \ref{cor:a055} below.

\begin{theorem}\label{thm:a015}
	Let $ \Lambda $ and $ \Gamma $ be subgroups of $ \Sp_{2n}(\Z) $ such that $ \Lambda\subseteq\Gamma $. Suppose that $ -I_{2n}\notin\Gamma $ or $ \rho(-I_n)=\mathrm{id}_V $. Let $ f\in L_{\rho,\Lambda}^1(\calH_n,V)\setminus\left\{0\right\} $. Then, we have the following:
	\begin{enumerate}[label=\textup{(\roman*)}]
		\item\label{thm:a015:1} Let $ C $ be a Borel measurable subset of $ \Sp_{2n}(\R) $ such that 
		\begin{equation}\label{eq:a043}
			CC^{-1}\cap\Gamma\subseteq\Lambda. 
		\end{equation}
		Then, denoting by $ (\Lambda C)^c $ the complement of the set $ \Lambda C $ in $ \Sp_{2n}(\R) $, we have
		\begin{equation}\label{eq:a056}
			\frac{\norm{P_{\Lambda\backslash\Gamma,\rho}f}_{L_{\rho,\Gamma}^1(\calH_n,V)}}{\norm f_{L_{\rho,\Lambda}^1(\calH_n,V)}}\geq 1-2\cdot\frac{\int_{\Lambda\backslash(\Lambda C)^c}\norm{\left(\Phi_\rho f\right)(g)}_V\,dg}{\norm{\Phi_\rho f}_{L^1(\Lambda\backslash\Sp_{2n}(\R),V)}}. 
		\end{equation}
		\item\label{thm:a015:2} Let $ S $ be a Borel measurable subset of $ \calH_n $ such that for all $ z_1,z_2\in S $, the following implication holds:
		\begin{equation}\label{eq:a020}
			\Gamma.z_1=\Gamma.z_2\ \Rightarrow\ \Lambda.z_1=\Lambda.z_2. 
		\end{equation}
		Then, denoting by $ (\Lambda.S)^c $ the complement of the set $ \Lambda.S $ in $ \calH_n $, we have
		\begin{equation}\label{eq:a017}
			\frac{\norm{P_{\Lambda\backslash\Gamma,\rho}f}_{L_{\rho,\Gamma}^1(\calH_n,V)}}{\norm f_{L_{\rho,\Lambda}^1(\calH_n,V)}}\geq 1-2\cdot\frac{\int_{\Lambda\backslash(\Lambda.S)^c}\norm{\rho\left(\Im(z)^{\frac12}\right)f(z)}_V\,d\mathsf v(z)}{\varepsilon_\Lambda\norm{f}_{L_{\rho,\Lambda}^1(\calH_n,V)}}. 
		\end{equation}
	\end{enumerate}
\end{theorem}

\begin{proof}
	\ref{thm:a015:1} By Lemma \ref{lem:a040}, we have that $ \Phi_\rho f\in L^1(\Lambda\backslash\Sp_{2n}(\R),V)\setminus\left\{0\right\} $. Thus, Theorem \ref{thm:a009} implies that
	\begin{equation}\label{eq:a041}
		\frac{\norm{P_{\Lambda\backslash\Gamma}\Phi_\rho f}_{L^1(\Gamma\backslash \Sp_{2n}(\R),V)}}{\norm{\Phi_\rho f}_{L^1(\Lambda\backslash \Sp_{2n}(\R),V)}}\geq 1-2\cdot\frac{\int_{\Lambda\backslash(\Lambda C)^c}\norm{\left(\Phi_\rho f\right)(g)}_V\,dg}{\norm{\Phi_\rho f}_{L^1(\Lambda\backslash\Sp_{2n}(\R),V)}}. 
	\end{equation}
	Since the left-hand sides in \eqref{eq:a056} and \eqref{eq:a041} coincide by Lemma \ref{lem:a034}\ref{lem:a034:3} and Lemma \ref{lem:a040}, this proves \ref{thm:a015:1}.
	
	\ref{thm:a015:2} Suppose that $ \varepsilon_\Lambda=\varepsilon_\Gamma $. Writing $ \Gamma_z=\left\{\gamma\in\Gamma:\gamma.z=z\right\} $ for $ z\in\calH_n $, let
	\[ S_0=\left\{z\in S:\Gamma_z\subseteq\left\{\pm I_{2n}\right\}\right\}. \]
	
	Let us prove that the subset
	\[ C=\left\{n_xa_yk:x+iy\in S_0,\ k\in K\right\} \]
	of $ \Sp_{2n}(\R) $ satisfies the condition \eqref{eq:a043}. In other words, assuming that $ g,g'\in C $ are such that $ \gamma:=gg'^{-1}\in\Gamma $, let us show that $ \gamma\in\Lambda $. Let $ z=g.(iI_n) $ and $ z'=g'.(iI_n) $. By acting on $ iI_n $ by $ g=\gamma g' $, we obtain
	\begin{equation}\label{eq:a044}
		z=\gamma.z',
	\end{equation}
	hence by \eqref{eq:a020} we have that
	\begin{equation}\label{eq:a045}
		z=\lambda.z'
	\end{equation}
	for some $ \lambda\in\Lambda $. The equalities \eqref{eq:a044} and \eqref{eq:a045} imply that
	\[ \lambda^{-1}\gamma.z'=z'. \]
	Since $ z'\in S_0 $, it follows that $ \lambda^{-1}\gamma\in\left\{\pm I_{2n}\right\} $, i.e., we have
	\[ \gamma\in\left\{\pm\lambda\right\}\cap\Gamma\subseteq\Lambda, \]
	where the last inclusion holds since $ \varepsilon_\Lambda=\varepsilon_\Gamma $. 
	
	Thus, the set $ C $ satisfies \eqref{eq:a043}, hence by \ref{thm:a015:1} we have
	\begin{equation}\label{eq:a051}
		\frac{\norm{P_{\Lambda\backslash\Gamma,\rho}f}_{L_{\rho,\Gamma}^1(\calH_n,V)}}{\norm f_{L_{\rho,\Lambda}^1(\calH_n,V)}}\geq 1-2\cdot\frac{\int_{\Lambda\backslash(\Lambda C)^c}\norm{\left(\Phi_\rho f\right)(g)}_V\,dg}{\norm{\Phi_\rho f}_{L^1(\Lambda\backslash\Sp_{2n}(\R),V)}}.  
	\end{equation}
	
	Let $ \mathbf1_{(\Lambda C)^c}:\Sp_{2n}(\R)\to\C $  and  $ \mathbf1_{(\Lambda.S_0)^c}:\calH_n\to\C $ be the indicator functions of the sets $ (\Lambda C)^c $ and $ (\Lambda.S_0)^c $, respectively. We have
	 \begin{equation}\label{eq:a050}
	 	\begin{aligned}
		\int_{\Lambda\backslash(\Lambda C)^c}\norm{\left(\Phi_\rho f\right)(g)}_V\,dg
		&\underset{\phantom{\text{Lem.\,\ref{lem:a040}}}}=\norm{\mathbf1_{(\Lambda C)^c}\,\Phi_\rho f}_{L^1(\Lambda\backslash\Sp_{2n}(\R),V)}\\
		&\underset{\phantom{\text{Lem.\,\ref{lem:a040}}}}{\overset{\eqref{eq:a048}}=}\norm{\Phi_\rho\left(\mathbf1_{(\Lambda.S_0)^c}\,f\right)}_{L^1(\Lambda\backslash\Sp_{2n}(\R),V)}\\
		&\overset{\text{Lem.\,\ref{lem:a040}}}=\norm{\mathbf1_{(\Lambda.S_0)^c}\,f}_{L_{\rho,\Lambda}^1(\calH_n,V)}\\
		&\underset{\phantom{\text{Lem.\,\ref{lem:a040}}}}{\overset{\eqref{eq:a084}}=}\varepsilon_\Lambda^{-1}\int_{\Lambda\backslash\left(\Lambda.S_0\right)^c}\norm{\rho\left(\Im(z)^{\frac12}\right)f(z)}_V\,d\mathsf v(z)\\
		&\underset{\phantom{\text{Lem.\,\ref{lem:a040}}}}=\varepsilon_\Lambda^{-1}\int_{\Lambda\backslash\left(\Lambda.S\right)^c}\norm{\rho\left(\Im(z)^{\frac12}\right)f(z)}_V\,d\mathsf v(z),
	\end{aligned} 
	 \end{equation}
	where the last equality holds since $ (\Lambda.S)^c $ and $ (\Lambda.S_0)^c $ differ by a $ \mathsf v $-null set. Namely, the sets $ S $ and $ S_0 $ differ by a subset of the set
 	\[ \left\{z\in\calH_n:\Gamma_z\setminus\left\{\pm I_{2n}\right\}\neq\emptyset\right\}, \]
 	which is a $ \mathsf v $-null set by \cite[Lemma 3]{gottschling61}. By the countability of $ \Lambda $, it follows that the sets $ \Lambda.S $ and $ \Lambda.S_0 $ also differ by a $ \mathsf v $-null set. Consequently, their complements in $ \calH_n $ differ by a $ \mathsf v $-null set as well.
 	
 	By Lemma \ref{lem:a040}, we have
 	\begin{equation}\label{eq:a049}
 		\norm{\Phi_\rho f}_{L^1(\Lambda\backslash\Sp_{2n}(\R),V)}=\norm{f}_{L_{\rho,\Lambda}^1(\calH_n,V)}. 
 	\end{equation}
	 By substituting \eqref{eq:a050} and \eqref{eq:a049} into the right-hand side of \eqref{eq:a051}, we obtain \eqref{eq:a017}. This finishes the proof of \ref{thm:a015:2} in the case when $ \varepsilon_\Lambda=\varepsilon_\Gamma $.
 	
 	Finally, suppose that $ \varepsilon_\Lambda\neq\varepsilon_\Gamma $. Then, $ -I_{2n}\in\Gamma\setminus\Lambda $. Thus, by the assumptions in the statement of the theorem, we have $ \rho(-I_n)=\mathrm{id}_V $ and hence, by \eqref{eq:a031}, $ f|_\rho(-I_{2n})=f $. Consequently, $ f $ belongs to $ L_{\rho,\pm\Lambda}^1(\calH_n,V) $ and satisfies 
 	\begin{equation}\label{eq:a054}
 		\norm{f}_{L_{\rho,\Lambda}^1(\calH_n,V)}=2\norm{f}_{L_{\rho,\pm\Lambda}^1(\calH_n,V)},
 	\end{equation}
	where $ \pm\Lambda $ denotes the subgroup of $ \Gamma $ generated by $ -I_{2n} $ and $ \Lambda $.
 	Moreover, we have
 	\begin{equation}\label{eq:a053}
 		P_{\Lambda\backslash\Gamma,\rho}f=2P_{(\pm\Lambda)\backslash\Gamma,\rho}f.
 	\end{equation}
 	Since $ \varepsilon_{\pm\Lambda}=\varepsilon_\Gamma $, we can apply \ref{thm:a015:2} to the Poincar\'e series $ P_{(\pm\Lambda)\backslash\Gamma,\rho}f $, obtaining the estimate
 	\[ \frac{\norm{P_{(\pm\Lambda)\backslash\Gamma,\rho}f}_{L_{\rho,\Gamma}^1(\calH_n,V)}}{\norm f_{L_{\rho,\pm\Lambda}^1(\calH_n,V)}}\geq 1-2\cdot\frac{\int_{\Lambda\backslash(\Lambda.S)^c}\norm{\rho\left(\Im(z)^{\frac12}\right)f(z)}_V\,d\mathsf v(z)}{2\norm{f}_{L_{\rho,\pm\Lambda}^1(\calH_n,V)}}, \]
 	which is equivalent to \eqref{eq:a017} by \eqref{eq:a054} and \eqref{eq:a053}. This finishes the proof of \ref{thm:a015:2}.
\end{proof}

\begin{corollary}\label{cor:a055}
	Let $ \Gamma $ be a subgroup of finite index in $ \Sp_{2n}(\Z) $, and let $ \Lambda $ be a subgroup of $ \Gamma $. Suppose that $ -I_{2n}\notin\Gamma $ or $ \rho(-I_n)=\mathrm{id}_V $. 
	Let $ p,q\in\R_{\geq1}\cup\left\{\infty\right\} $ such that $ \frac1p+\frac1q=1 $. 
	Let $ f\in L_{\rho,\Lambda}^1(\calH_n,V) $ such that $ P_{\Lambda\backslash\Gamma,\rho}f\in L^p_{\rho,\Gamma}(\calH_n,V) $.
	Then, we have the following:
	\begin{enumerate}[label=\textup{(\roman*)}]
		\item\label{cor:a055:1} Let $ C $ be a Borel measurable subset of $ \Sp_{2n}(\R) $ such that 
		\[ 	CC^{-1}\cap\Gamma\subseteq\Lambda.  \]
		Then, denoting by $ (\Lambda C)^c $ the complement of the set $ \Lambda C $ in $ \Sp_{2n}(\R) $, we have
		\begin{equation}\label{eq:a057}
			\begin{aligned}
			\norm{P_{\Lambda\backslash\Gamma,\rho}f}_{L_{\rho,\Gamma}^p(\calH_n,V)}
			\geq\frac1{\vol(\Gamma\backslash\Sp_{2n}(\R))^{\frac1q}}\bigg(&\int_{\Lambda\backslash\Lambda C}\norm{\left(\Phi_\rho f\right)(g)}_V\,dg\\&-\int_{\Lambda\backslash(\Lambda C)^c}\norm{\left(\Phi_\rho f\right)(g)}_V\,dg\bigg).
		\end{aligned} 
		\end{equation}
		\item\label{cor:a055:2} Let $ S $ be a Borel measurable subset of $ \calH_n $ such that for all $ z_1,z_2\in S $, the following implication holds:
			\[ \Gamma.z_1=\Gamma.z_2\ \Rightarrow\ \Lambda.z_1=\Lambda.z_2.  \]
		Then, denoting by $ (\Lambda.S)^c $ the complement of the set $ \Lambda.S $ in $ \calH_n $, we have
		\begin{equation}\label{eq:a058}
			 \begin{aligned}
			\norm{P_{\Lambda\backslash\Gamma,\rho}f}_{L_{\rho,\Gamma}^p(\calH_n,V)}
			\geq \frac1{\varepsilon_\Lambda\vol(\Gamma\backslash\Sp_{2n}(\R))^{\frac1q}}\bigg(&\int_{\Lambda\backslash\Lambda.S}\norm{\rho\left(\Im(z)^{\frac12}\right)f(z)}_V\,d\mathsf v(z)\\
			&-\int_{\Lambda\backslash(\Lambda.S)^c}\norm{\rho\left(\Im(z)^{\frac12}\right)f(z)}_V\,d\mathsf v(z)\bigg).
		\end{aligned} 
		\end{equation}
	\end{enumerate}
\end{corollary}

\begin{proof}
	\ref{cor:a055:1} Applying Theorem \ref{thm:a015}\ref{thm:a015:1} and multiplying \eqref{eq:a056} by $ \norm{\Phi_\rho f}_{L^1(\Lambda\backslash\Sp_{2n}(\R),V)} $, by \eqref{eq:a049} we obtain
	\begin{equation}\label{eq:a059}
		\begin{aligned}
		\norm{P_{\Lambda\backslash\Gamma,\rho}f}_{L_{\rho,\Gamma}^1(\calH_n,V)}
		&\geq \int_{\Lambda\backslash\Sp_{2n}(\R)}\norm{\left(\Phi_\rho f\right)(g)}_V\,dg-2\int_{\Lambda\backslash(\Lambda C)^c}\norm{\left(\Phi_\rho f\right)(g)}_V\,dg\\
		&=\int_{\Lambda\backslash\Lambda C}\norm{\left(\Phi_\rho f\right)(g)}_V\,dg-\int_{\Lambda\backslash(\Lambda C)^c}\norm{\left(\Phi_\rho f\right)(g)}_V\,dg.
	\end{aligned}
	\end{equation}
	The inequality \eqref{eq:a057} follows by applying to the left-hand side of \eqref{eq:a059} the estimate 
	\begin{equation}\label{eq:a061}
		\begin{aligned}
		\norm\phi_{L_{\rho,\Gamma}^1(\calH_n,V)}&\overset{\phantom{\eqref{eq:025}}}\leq\left(\varepsilon_\Gamma^{-1}\vol(\Gamma\backslash\calH_n)\right)^{\frac1q}\norm\phi_{L_{\rho,\Gamma}^p(\calH_n,V)}\\
		&\overset{\eqref{eq:025}}=\vol(\Gamma\backslash\Sp_{2n}(\R))^{\frac1q}\norm\phi_{L_{\rho,\Gamma}^p(\calH_n,V)},\quad\phi\in L_{\rho,\Gamma}^p(\calH_n,V),
	\end{aligned} 
	\end{equation}
	which holds by Hölder's inequality.
	
	\ref{cor:a055:2} We apply Theorem \ref{thm:a015}\ref{thm:a015:2} and multiply \eqref{eq:a017} by $ \norm f_{L_{\rho,\Lambda}^1(\calH_n,V)} $, obtaining
	\begin{equation}\label{eq:a060}
		\begin{aligned}
			&\norm{P_{\Lambda\backslash\Gamma,\rho}f}_{L_{\rho,\Gamma}^1(\calH_n,V)}\\
			&\qquad\geq \varepsilon_\Lambda^{-1}\left(\int_{\Lambda\backslash\calH_n}\norm{\rho\left(\Im(z)^{\frac12}\right)f(z)}_V\,d\mathsf v(z)-2\int_{\Lambda\backslash(\Lambda.S)^c}\norm{\rho\left(\Im(z)^{\frac12}\right)f(z)}_V\,d\mathsf v(z)\right)\\
			&\qquad= \varepsilon_\Lambda^{-1}\left(\int_{\Lambda\backslash\Lambda.S}\norm{\rho\left(\Im(z)^{\frac12}\right)f(z)}_V\,d\mathsf v(z)-\int_{\Lambda\backslash(\Lambda.S)^c}\norm{\rho\left(\Im(z)^{\frac12}\right)f(z)}_V\,d\mathsf v(z)\right).
		\end{aligned}
	\end{equation}
	The inequality \eqref{eq:a058} follows by applying \eqref{eq:a061} to the left-hand side of \eqref{eq:a060}.	
\end{proof}

\section{Application to Siegel Poincar\'e series of polynomial type}\label{sec:a200}

Let $ n\in\Z_{>0} $ and $ \omega=(\omega_1,\ldots,\omega_n)\in\Z^n $ with $ \omega_1\geq\ldots\geq\omega_n>2n $. Let $ \rho $ be an irreducible polynomial representation of $ \GL_n(\C) $ of highest weight $ \omega $, realized on a complex finite-dimensional Hilbert space $ V $, such that the restriction $ \rho\big|_{\U(n)} $ is unitary. The principal congruence subgroup of $ \Sp_{2n}(\Z) $ of level $ N\in\Z_{>0} $ is the group
\[ \Gamma^n(N)=\left\{\gamma\in\Sp_{2n}(\Z):\gamma\equiv I_{2n}\pmod N\right\}. \]

The space $ S_\rho(\Gamma^n(N)) $ of Siegel cusp forms of weight $ \rho $ for $ \Gamma^n(N) $ is the finite-dimensional complex vector space of holomorphic functions $ f:\calH_n\to V $ that have the following two properties:
\begin{enumerate}[label=\textup{(\arabic*)}]
	\item\label{enum:a071:1} $ f\big|_\rho\gamma=f $ for all $ \gamma\in\Gamma^n(N) $.
	\item $ \sup_{z\in\calH_n}\norm{\rho\left(\Im(z)^{\frac12}\right)f(z)}_V<\infty $.
\end{enumerate}

Let $ \C[X_{r,s}:1\leq r,s\leq n] $ denote the ring of polynomials with complex coefficients in the $ n^2 $ variables $ X_{r,s} $ with $ r,s\in\left\{1,\ldots,n\right\} $. As in \cite[(16)]{zunar25a}, given $ \mu\in\C[X_{r,s}:1\leq r,s\leq n] $ and $ v\in V $, let $ f_{\mu,v}\in L_\rho^1(\calH_n,V) $ be given by
\[ f_{\mu,v}(z)=\mu\left((z-iI_n)(z+iI_n)^{-1}\right)\,\rho\left(\frac1{2i}(z+iI_n)\right)^{-1}v,\quad z\in\calH_n. \]
Note that $ f_{\mu,v}=0 $ if the restriction $ \mu\big|_{M_n^{\mathrm{sym}}(\mathbb C)} $ of $ \mu $ to the space of complex symmetric $ n\times n $ matrices vanishes identically.
The following proposition is a special case of \cite[Theorem 1.1]{zunar25a}.

\begin{proposition}\label{prop:a072}
	Let $ N\in\Z_{>0} $. For every $ \mu\in\C[X_{r,s}:1\leq r,s\leq n] $ and $ v\in V $, the Poincar\'e series
	\[ \begin{aligned}
		\left(P_{\Gamma^n(N),\rho}f_{\mu,v}\right)(z)=\sum_{\left(\begin{smallmatrix}A&B\\C&D\end{smallmatrix}\right)\in\Gamma^n(N)}&\mu\bigg(\Big(Az+B-i(Cz+D)\Big)\Big(Az+B+i(Cz+D)\Big)^{-1}\bigg)\\
		&\cdot\rho\left(\frac1{2i}\Big(Az+B+i(Cz+D)\Big)\right)^{-1}v
	\end{aligned} \]
	converges absolutely and uniformly on compact subsets of $ \calH_n $ and defines an element of $ S_\rho(\Gamma^n(N)) $. Moreover, we have
	\[ S_\rho(\Gamma^n(N))=\mathrm{span}_\C\left\{P_{\Gamma^n(N),\rho}f_{\mu,v}:\mu\in\C[X_{r,s}:1\leq r,s\leq n],\,v\in V\right\}. \]
\end{proposition}

Given $ x\in\R^n $, let $ h_x=\mathrm{diag}\left(e^{x_1},\ldots,e^{x_n},e^{-x_1},\ldots,e^{-x_n}\right)\in \Sp_{2n}(\R) $ and $ d_x=\diag(x_1,\ldots,x_n)\allowbreak\in\allowbreak M_n(\R) $.
By Cartan's KAK decomposition \cite[Theorem 5.20]{knapp86}, every $ g\in\Sp_{2n}(\R) $ has a factorization
\begin{equation}\label{eq:065}
	g=kh_xk'
\end{equation}
with $ k,k'\in K $ and $ x\in\R^n $. By \cite[Lemma 6.5]{zunar25a}, given $ \mu\in\C[X_{r,s}:1\leq r,s\leq n] $ and $ v\in V $, the function $ \Phi_\rho f_{\mu,v}:\Sp_{2n}(\R)\to V $ is given by
\[ \left(\Phi_\rho f_{\mu,v}\right)(k_uh_xk_{u'})=\mu\left(u\tanh(d_x)u^\top\right)\,\rho\left((u')^\top\cosh(d_x)^{-1}u^\top\right)v \]
for all $ u,u'\in\U(n) $ and $ x\in\R^n $.

For every $ t\in\R_{>0} $, let
\[ A_t^+=\left\{x=(x_1,\ldots,x_n)\in\R^n:t>x_1>\ldots>x_n>0\right\}. \]
Given $ \mu\in\C[X_{r,s}:1\leq r,s\leq n] $ and $ v\in V $, let $ \varphi_{\rho,\mu,v}:A_1^+\times\U(n)\to\R_{\geq0} $,
\[ \varphi_{\rho,\mu,v}(x,u)=\abs{\mu\left(ud_x^{\frac12}u^\top\right)}\,\norm{\rho\left((I_n-d_x)^{\frac12}u^\top\right)v}_V\frac{\prod_{1\leq r<s\leq n}(x_r-x_s)}{\prod_{r=1}^n(1-x_r)^{n+1}}. \]
Given $ N\in\Z_{>0} $, let
\[ M_n(N)=\left(\sqrt{1+\frac{4n}{N^2}}+\sqrt{\frac{4n}{N^2}}\right)^{-2}. \]

\begin{theorem}\label{thm:a076}
	Let $ N\in\mathbb Z_{\geq3} $, $ v\in V\setminus\left\{0\right\} $, and $ \mu\in\mathbb C[X_{r,s}:1\leq r,s\leq n] $ such that $ \mu\big|_{M_n^{\mathrm{sym}}(\mathbb C)} $ is not identically zero. Then, we have
	\begin{equation}\label{eq:a075}
		\frac{\norm{P_{\Gamma^n(N),\rho}f_{\mu,v}}_{L_{\rho,\Gamma^n(N)}^1(\calH_n,V)}}{\norm{f_{\mu,v}}_{L_{\rho}^1(\calH_n,V)}}\geq 2\cdot\frac{\int_{A_{M_n(N)}^+}\int_{\U(n)}\varphi_{\rho,\mu,v}(x,u)\,du\,dx}{\int_{A_1^+}\int_{\U(n)}\varphi_{\rho,\mu,v}(x,u)\,du\,dx}-1. 
	\end{equation}
\end{theorem}

\begin{proof}
	We apply Theorem \ref{thm:a015}\ref{thm:a015:1} with $ \Gamma=\Gamma^n(N) $, $ \Lambda=\left\{1_{\Sp_{2n}(\Z)}\right\} $, $ f=f_{\mu,v} $, and 
	\[ C=K\left\{h_x:x\in\left[0,\artanh\sqrt{M_n(N)}\right[^n\right\}K. \]
	By \cite[proof of Theorem 8.2]{zunar25a}, we have
	\[ CC^{-1}\cap\Gamma^n(N)=\left\{1_{\Sp_{2n}(\R)}\right\}. \]
	Thus, Theorem \ref{thm:a015}\ref{thm:a015:1} implies that 
	\begin{equation}\label{eq:a072}
		\begin{aligned}
		\frac{\norm{P_{\Gamma^n(N),\rho}f_{\mu,v}}_{L_{\rho,\Gamma^n(N)}^1(\calH_n,V)}}{\norm{f_{\mu,v}}_{L_{\rho}^1(\calH_n,V)}}
		&\geq 1-2\cdot\frac{\int_{\Sp_{2n}(\R)\setminus C}\norm{\left(\Phi_\rho f_{\mu,v}\right)(g)}_V\,dg}{\norm{\Phi_\rho f_{\mu,v}}_{L^1(\Sp_{2n}(\R),V)}}\\
		&=2\cdot\frac{\int_{C}\norm{\left(\Phi_\rho f_{\mu,v}\right)(g)}_V\,dg}{\norm{\Phi_\rho f_{\mu,v}}_{L^1(\Sp_{2n}(\R),V)}}-1.
	\end{aligned} 
	\end{equation}
	By \cite[(52) and (53)]{zunar25a}, there exists $ c\in\R_{>0} $ such that
	\begin{equation}\label{eq:a073}
		\int_{C}\norm{\left(\Phi_\rho f_{\mu,v}\right)(g)}_V\,dg=c\int_{A_{M_n(N)}^+}\int_{\U(n)}\varphi_{\rho,\mu,v}(x,u)\,du\,dx 
	\end{equation}
	and 
	\begin{equation}\label{eq:a074}
		\norm{\Phi_\rho f_{\mu,v}}_{L^1(\Sp_{2n}(\R),V)}=c\int_{A_1^+}\int_{\U(n)}\varphi_{\rho,\mu,v}(x,u)\,du\,dx.
	\end{equation}
	Substituting \eqref{eq:a073} and \eqref{eq:a074} into \eqref{eq:a072}, we obtain \eqref{eq:a075}.
\end{proof}

\section{The case of determinantal parameters}

Let us retain the notation and assumptions of Section~\ref{sec:a200}. In the case when $ \rho=\det^m:\GL_n(\C)\to\C^\times $ for some $ m\in\Z_{>2n} $, $ \mu=\det^l $ for some $ l\in\Z_{\geq0} $, and $ v=1 $, the function $ f_{\mu,v} $ is given by
\[ f_{\det^l,1}(z)=(2i)^{mn}\frac{\det(z-iI_n)^l}{\det(z+iI_n)^{l+m}},\quad z\in\calH_n, \]
the Siegel cusp form $ P_{\Gamma^n(N),\rho}f_{\mu,v}\in S_{\rho}(\Gamma^n(N)) $ is given by 
\[ P_{\Gamma^n(N),\det^m}f_{\det^l,1}(z)=(2i)^{mn}\sum_{\left(\begin{smallmatrix}
		A&B\\C&D
	\end{smallmatrix}\right)\in\Gamma^n(N)}
	\frac{\det\big(Az+B-i(Cz+D)\big)^l}{\det\big(Az+B+i(Cz+D)\big)^{l+m}},\quad z\in\calH_n, \]
and Theorem \ref{thm:a076} simplifies into the part \ref{cor:a078:i} of the following corollary.

\begin{corollary}\label{cor:a078}
	Let $ n\in\Z_{>0} $, $ m\in\Z_{>2n} $, $ l\in\Z_{\geq0} $, and $ p\in\left[0,1\right[ $. Let  $ \varphi_{n,m,l}:A_1^+\to\R_{\geq0} $,
	\[ \varphi_{n,m,l}(x)=\left(\prod_{r=1}^nx_r^{\frac l2}(1-x_r)^{\frac m2-n-1}\right)\prod_{1\leq r<s\leq n}(x_r-x_s). \]
	Then, we have the following:
	\begin{enumerate}[label=\textup{(\roman*)}]
		\item\label{cor:a078:i} For every $ N\in\Z_{\geq3} $, we have
		\begin{equation}\label{eq:a501}
			\frac{\norm{P_{\Gamma^n(N),\det^m}f_{\det^l,1}}_{L_{\det^m,\Gamma^n(N)}^1(\calH_n,\C)}}{\norm{f_{\det^l,1}}_{L_{\det^m}^1(\calH_n,\C)}}\geq 2\cdot\frac{\int_{A_{M_n(N)}^+}\varphi_{n,m,l}(x)\,dx}{\int_{A_1^+}\varphi_{n,m,l}(x)\,dx}-1.
		\end{equation}
		\item\label{cor:a078:ii} There exists $ N^{(p)}_{n,m,l} $, defined as the smallest integer $ N\geq3 $ such that 
		\begin{equation}\label{eq:a500}
			\frac{\int_{A_{M_n(N)}^+}\varphi_{n,m,l}(x)\,dx}{\int_{A_1^+}\varphi_{n,m,l}(x)\,dx}>\frac{p+1}2.
		\end{equation}
		\item\label{cor:a078:iii} For every integer $ N\geq N^{(p)}_{n,m,l} $, we have
			\[ \frac{\norm{P_{\Gamma^n(N),\det^m}f_{\det^l,1}}_{L_{\det^m,\Gamma^n(N)}^1(\calH_n,\C)}}{\norm{f_{\det^l,1}}_{L_{\rho}^1(\calH_n,\C)}}>p.  \]
	\end{enumerate}
\end{corollary}

\begin{proof}[Proof of \ref{cor:a078:ii} and \ref{cor:a078:iii}]
	Since the set $ A_1^+ $ equals the increasing union $ \bigcup_{N=3}^\infty A_{M_n(N)}^+ $, by the monotone convergence theorem the left-hand side of \eqref{eq:a500} is a non-decreasing function of $ N\in\Z_{\geq3} $ and tends to $ 1 $ as $ N $ tends to infinity. Thus, \ref{cor:a078:ii} holds, and every integer $ N\geq N^{(p)}_{n,m,l} $ satisfies the inequality \eqref{eq:a500}, which is equivalent to the right-hand side of \eqref{eq:a501} being strictly greater than $ p $. Thus, \eqref{eq:a501} implies \ref{cor:a078:iii}.
\end{proof}

\begin{remark}
	In the case when $ p=0 $, Corollary \ref{cor:a078}\ref{cor:a078:iii} implies that the Siegel cusp form $ P_{\Gamma^n(N),\det^m}f_{\det^l,1} $ does not vanish identically for all integers $ N\geq N^{(0)}_{n,m,l} $. This non-vanishing result has been proved in \cite[Theorem 8.2]{zunar25a} by applying a variant \cite[Proposition 8.1]{zunar25a} of Mui\'c's integral non-vanishing criterion \cite[Theorem 4.1]{muic09} for Poincar\'e series.
\end{remark}

The values of integers $ N^{(p)}_{n,m,l} $ for $ n\in\left\{1,2\right\} $, $ p\in\left\{0,0.5,0.9\right\} $, $ m\in\left\{2n+1\right.,\allowbreak2n+2,\allowbreak\ldots,\allowbreak\left.2n+10\right\} $, and $ l\in\left\{0,1,2,3\right\} $ are given in Tables \ref{table:a101} and \ref{table:a102}. We computed these values using Wolfram Mathematica 14.3 \cite{wolfram25}; the code can be found in \cite{zunar26}.

\begin{table}[h!]
	\caption{Values of $ N^{(p)}_{1,m,l} $ for $ m\in\left\{3,4,\ldots,12\right\} $, $ l\in\left\{0,1,2,3\right\} $, and $ p\in\left\{0,0.5,0.9\right\} $}\label{table:a101}
	\centering\small
	\begin{tabular}{cccccccccccccccc}
		\toprule
		&& \multicolumn{4}{c}{$ p=0 $} && \multicolumn{4}{c}{$ p=0.5 $} && \multicolumn{4}{c}{$ p=0.9 $} \\
		\cmidrule(rl){3-6} \cmidrule(rl){8-11} \cmidrule(rl){13-16}
		\multicolumn{1}{c}{$ m $} && \multicolumn{4}{c}{$ l $} && \multicolumn{4}{c}{$ l $} && \multicolumn{4}{c}{$ l $} \\
		\cmidrule(rl){3-6} \cmidrule(rl){8-11} \cmidrule(rl){13-16}
		&& 0 & 1 & 2 & 3 && 0 & 1 & 2 & 3 && 0 & 1 & 2 & 3 \\
		\midrule
		3 && 14 & 23 & 32 & 40 && 62 & 101 & 140 & 179 && 1598 & 2591 & 3596 & 4606\\
		4 && 6 & 9 & 12 & 15 && 14 & 21 & 28 & 35 && 78 & 117 & 156 & 195\\
		5 && 4 & 6 & 8 & 10 && 8 & 12 & 15 & 18 && 28 & 40 & 51 & 63\\
		6 && 4 & 5 & 6 & 7 && 6 & 8 & 11 & 13 && 16 & 22 & 28 & 34\\
		7 && 3 & 4 & 5 & 6 && 5 & 7 & 8 & 10 && 12 & 15 & 19 & 23\\
		8 && 3 & 4 & 5 & 5 && 4 & 6 & 7 & 8 && 9 & 12 & 14 & 17\\
		9 && 3 & 3 & 4 & 5 && 4 & 5 & 6 & 7 && 8 & 10 & 12 & 14\\
		10 && 3 & 3 & 4 & 4 && 4 & 5 & 5 & 6 && 7 & 8 & 10 & 12\\
		11 && 3 & 3 & 4 & 4 && 3 & 4 & 5 & 6 && 6 & 7 & 9 & 10\\
		12 && 3 & 3 & 3 & 4 && 3 & 4 & 5 & 5 && 5 & 7 & 8 & 9\\
		\bottomrule
	\end{tabular}
	\end{table}

\begin{table}[h!]
	\caption{Values of $ N^{(p)}_{2,m,l} $ for $ m\in\left\{5,6,\ldots,14\right\} $, $ l\in\left\{0,1,2,3\right\} $, and $ p\in\left\{0,0.5,0.9\right\} $}\label{table:a102}
	\centering\small
	\begin{tabular}{cccccccccccccccc}
		\toprule
		&& \multicolumn{4}{c}{$ p=0 $} && \multicolumn{4}{c}{$ p=0.5 $} && \multicolumn{4}{c}{$ p=0.9 $} \\
		\cmidrule(rl){3-6} \cmidrule(rl){8-11} \cmidrule(rl){13-16}
		\multicolumn{1}{c}{$ m $} && \multicolumn{4}{c}{$ l $} && \multicolumn{4}{c}{$ l $} && \multicolumn{4}{c}{$ l $} \\
		\cmidrule(rl){3-6} \cmidrule(rl){8-11} \cmidrule(rl){13-16}
		&& 0 & 1 & 2 & 3 && 0 & 1 & 2 & 3 && 0 & 1 & 2 & 3 \\
		\midrule
		5 && 77 & 107 & 137 & 167 && 349 & 484 & 620 & 756 && 9037 & 12543 & 16066 & 19598\\
		6 && 25 & 33 & 41 & 49 && 59 & 79 & 99 & 118 && 331 & 442 & 552 & 662\\
		7 && 15 & 20 & 24 & 28 && 29 & 38 & 46 & 54 && 99 & 128 & 157 & 185\\
		8 && 11 & 14 & 17 & 20 && 19 & 24 & 29 & 34 && 51 & 65 & 78 & 91\\
		9 && 9 & 11 & 14 & 16 && 15 & 18 & 22 & 25 && 33 & 41 & 49 & 57\\
		10 && 8 & 10 & 11 & 13 && 12 & 15 & 17 & 20 && 25 & 30 & 36 & 41\\
		11 && 7 & 8 & 10 & 11 && 10 & 12 & 14 & 17 && 20 & 24 & 28 & 32\\
		12 && 6 & 8 & 9 & 10 && 9 & 11 & 13 & 14 && 16 & 20 & 23 & 26\\
		13 && 6 & 7 & 8 & 9 && 8 & 10 & 11 & 13 && 14 & 17 & 19 & 22\\
		14 && 5 & 6 & 7 & 8 && 7 & 9 & 10 & 11 && 12 & 15 & 17 & 19\\
		\bottomrule
	\end{tabular}
\end{table}

\section{Application to the classical Poincar\'e series}\label{sec:a201}

Let $ m\in\Z_{\geq3} $ and $ N\in\Z_{>0} $ such that $ m $ is even if $ N\in\left\{1,2\right\} $. In this section, we study a family of Siegel cusp forms in $ S_m(\Gamma(N))\coloneqq S_{\rho_m}(\Gamma(N)) $, where $ \rho_m $ is the character of $ \GL_1(\C) $ given by 
\[ \rho_m(z)=z^m,\quad z\in\GL_1(\C)\equiv\C^\times, \]
and $ \Gamma(N) $ is the principal congruence subgroup $ \Gamma^1(N) $ of $ \Sp_2(\Z)=\SL_2(\Z) $. 
As the notation suggests, the space $ S_m(\Gamma(N)) $ coincides with the standardly defined space of holomorphic cusp forms of weight $ m $ for $ \Gamma(N) $ on the upper half-plane $ \calH=\calH_1 $. We endow $ S_m(\Gamma(N)) $ with the Petersson inner product
\[ \scal{f_1}{f_2}_{S_m(\Gamma(N))}=\varepsilon_{\Gamma(N)}^{-1}\int_{\Gamma(N)\backslash\calH}f_1(z)\,\overline{f_2(z)}\,\Im(z)^m\,d\mathsf v(z),\quad f_1,f_2\in S_m(\Gamma(N)). \]
The elements of $ S_m(\Gamma(N)) $ lift via $ \Phi_{\rho_m} $ to cuspidal automorphic forms on $ \SL_2(\R)=\Sp_2(\R) $ (see, e.g., \cite[Proposition 2.1]{gelbart75}).

We recall that by \cite[(1.1.7)]{miyake06}, we have
\begin{equation}\label{eq:a062}
	\Im(g.z)=\frac{\Im(z)}{\abs{cz+d}^2},\quad g=\begin{pmatrix}a&b\\c&d\end{pmatrix}\in\SL_2(\R),\ z\in\calH.
\end{equation}
Let
\[ \Gamma(N)_\infty=\left\{\begin{pmatrix}a&b\\c&d\end{pmatrix}\in\Gamma(N):c=0\right\}.  \]
For every $ l\in\Z_{>0} $, the function $ f_{\frac lN}:\calH\to\C $, 
\[ f_{\frac lN}(z)=e^{2\pi i\frac lNz}, \]
belongs to $ L^1_{\rho_m,\Gamma(N)_\infty}(\calH,\C) $.
The following proposition is well known (see, e.g., \cite[Corollary 2.6.11]{miyake06}).
\begin{proposition}
	Let $ m\in\Z_{\geq3} $ and $ N\in\Z_{>0} $ such that $ m $ is even if $ N\in\left\{1,2\right\} $. Then, for every $ l\in\Z_{>0} $, the Poincar\'e series
	\begin{equation}\label{eq:a071}
		\left(P_{\Gamma(N)_\infty\backslash\Gamma(N),\rho_m}f_{\frac lN}\right)(z)=\sum_{\left(\begin{smallmatrix}a&b\\c&d\end{smallmatrix}\right)\in\Gamma(N)_\infty\backslash\Gamma(N)}(cz+d)^{-m}e^{2\pi i\frac{l}N\cdot\frac{az+b}{cz+d}},\quad z\in\calH,
	\end{equation}
	converges absolutely and uniformly on compact subsets of $ \calH $. Moreover, we have
	\[ S_m(\Gamma(N))=\mathrm{span}_\C\left\{P_{\Gamma(N)_\infty\backslash\Gamma(N),\rho_m}f_{\frac lN}:l\in\Z_{>0}\right\}. \]
\end{proposition}

Every cusp form $ f\in S_m(\Gamma(N)) $ has an absolutely convergent Fourier expansion
\[ f(z)=\sum_{l=1}^\infty a_l(f)\,e^{2\pi i\frac lNz},\quad z\in\calH, \]
for some $ a_l(f)\in\C $.
The cusp forms $ P_{\Gamma(N)_\infty\backslash\Gamma(N),\rho_m}f_{\frac lN} $, known as the classical Poincar\'e series, are famous for their following property \cite[Theorem 2.6.10]{miyake06}: for all $ f\in S_m(\Gamma(N)) $ and $ l\in\Z_{>0} $, we have
\begin{equation}\label{eq:a600}
	a_l(f)=\frac{\varepsilon_{\Gamma(N)}(4\pi l)^{m-1}}{N^m(m-2)!}\,\scal f{P_{\Gamma(N)_\infty\backslash\Gamma(N),\rho_m}f_{\frac lN}}_{S_m(\Gamma(N))}.
\end{equation}
 
We note that if $ N\in\left\{1,2\right\} $, then $ -I_2\in\Gamma(N) $, hence by \cite[(2.1.11)]{miyake06} we have that $ S_m(\Gamma(N))=0 $ if $ m $ is odd.

\begin{theorem}\label{thm:a079}
	Let $ m\in\Z_{\geq3} $ and $ N\in\Z_{>0} $ such that $ m $ is even if $ N\in\left\{1,2\right\} $. Then, for every $ l\in\Z_{>0} $, we have
	\begin{equation}\label{eq:a066}
		\frac{\norm{P_{\Gamma(N)_\infty\backslash\Gamma(N),\rho_m}f_{\frac lN}}_{L_{\rho_m,\Gamma(N)}^1(\calH,\C)}}{\norm{f_{\frac lN}}_{L_{\rho_m,\Gamma(N)_\infty}^1(\calH,\C)}}\geq1-2\cdot\frac{\gamma\left(\frac m2-1,\frac{2\pi l}{N^2}\right)}{\Gamma\left(\frac m2-1\right)},
	\end{equation}
	where the symbol $ \Gamma $ on the right-hand side denotes the gamma function, given by 
	\[ \Gamma(s)=\int_0^\infty t^{s-1}e^{-t}\,dt,\quad\Re(s)>0, \] 
	while $ \gamma $ denotes the lower incomplete gamma function, given by 
	\[ \gamma(s,x)=\int_0^x t^{s-1}e^{-t}\,dt,\quad\Re(s)>0,\ x\in\R_{>0}. \]
\end{theorem}

\begin{proof}
	We apply Theorem \ref{thm:a015}\ref{thm:a015:2} with $ \Gamma=\Gamma(N) $, $ \Lambda=\Gamma(N)_\infty $, $ \rho=\rho_m $, $ f=f_{\frac lN} $, and 
	\begin{equation}\label{eq:a082}
		S=\left\{z\in\calH:\Im(z)>\frac1N\right\}.
	\end{equation}
	
	Let us prove that $ S $ satisifes \eqref{eq:a020}, i.e., that for all $ z_1,z_2\in S $, the following implication holds:
	\[ \Gamma(N).z_1=\Gamma(N).z_2\quad\Rightarrow\quad\Gamma(N)_\infty.z_1=\Gamma(N)_\infty.z_2. \]
	Let $ z_1,z_2\in S $ such that $ \Gamma(N).z_1=\Gamma(N).z_2 $. Then, $ z_2=\gamma.z_1 $ for some $ \gamma=\begin{pmatrix}a&b\\c&d\end{pmatrix}\in\Gamma(N) $. If $ c\neq0 $, then $ \abs c\geq N $, hence we have
	\[ \begin{aligned}
		\frac1N&\overset{\eqref{eq:a082}}<\Im(z_2)=\Im(\gamma.z_1)\overset{\eqref{eq:a062}}=\frac{\Im(z_1)}{\abs{cz_1+d}^2}=\frac{\Im(z_1)}{(c\Re(z_1)+d)^2+(c\Im(z_1))^2}\\
		&\leq\frac{\Im(z_1)}{(c\Im(z_1))^2}=\frac1{c^2\Im(z_1)}<\frac1{N^2\cdot\frac1N}=\frac1N,
	\end{aligned} \]
	which is a contradiction. Thus, we have $ c=0 $, which means that $ \gamma\in\Gamma(N)_\infty $ and hence $ \Gamma(N)_\infty.z_1=\Gamma(N)_\infty.z_2 $.
	
	By Theorem \ref{thm:a015}\ref{thm:a015:2}, it follows that, denoting $ S^c=\calH\setminus S $, we have
	\begin{equation}\label{eq:a063}
		\frac{\norm{P_{\Gamma(N)_\infty\backslash\Gamma(N),\rho_m}f_{\frac lN}}_{L_{\rho_m,\Gamma(N)}^1(\calH,\C)}}{\norm{f_{\frac lN}}_{L_{\rho_m,\Gamma(N)_\infty}^1(\calH,\C)}}\geq 1-2\cdot\frac{\int_{\Gamma(N)_\infty\backslash S^c}\Im(z)^{\frac m2}\abs{e^{2\pi i\frac{ l}Nz}}\,d\mathsf v(z)}{\varepsilon_{\Gamma(N)_\infty}\norm{f_{\frac lN}}_{L_{\rho_m,\Gamma(N)_\infty}^1(\calH,\C)}}. 
	\end{equation}
	We have
	\begin{equation}\label{eq:a064}
		\begin{aligned}
		\int_{\Gamma(N)_\infty\backslash S^c}&\Im(z)^{\frac m2}\abs{e^{2\pi i\frac{ l}Nz}}\,d\mathsf v(z)
		=\int_0^{\frac1N}\int_0^Ny^{\frac m2}e^{-\frac{2\pi l}Ny}\,\frac{dx\,dy}{y^2}\\
		&=\frac{N^{\frac m2}}{(2\pi l)^{\frac m2-1}}\int_0^{\frac{2\pi l}{N^2}}t^{\frac m2-2}e^{-t}\,dt=\frac{N^{\frac m2}}{(2\pi l)^{\frac m2-1}}\,\gamma\left(\frac m2-1,\frac{2\pi l}{N^2}\right),
	\end{aligned}
	\end{equation}
	where the next-to-last equality follows from the change of variables $ t=\frac{2\pi l}Ny $.
	Similarly, we have
	\begin{equation}\label{eq:a065}
		\begin{aligned}
		\varepsilon_{\Gamma(N)_\infty}&\norm{f_{\frac lN}}_{L_{\rho_m,\Gamma(N)_\infty}^1(\calH,\C)}
		\overset{\eqref{eq:a084}}=\int_{\Gamma(N)_\infty\backslash\calH}\Im(z)^{\frac m2}\abs{e^{2\pi i\frac lNz}}\,d\mathsf v(z)\\
		&=\int_0^{\infty}\int_0^Ny^{\frac m2}e^{-\frac{2\pi l}Ny}\,\frac{dx\,dy}{y^2}=\frac{N^{\frac m2}}{(2\pi l)^{\frac m2-1}}\,\Gamma\left(\frac m2-1\right).
	\end{aligned} 
	\end{equation}
	By substituting \eqref{eq:a064} and \eqref{eq:a065} into \eqref{eq:a063}, we obtain \eqref{eq:a066}.
\end{proof}

\begin{corollary}
	Let $ m\in\Z_{\geq3} $, $ l\in\Z_{>0} $, and $ p\in\left[0,1\right[ $. Then, we have the following:
	\begin{enumerate}[label=\textup{(\roman*)}]
		\item\label{cor:a079:i} There exists $ N^{(p)}_{m,l} $, defined as the smallest integer $ N\geq2-(-1)^m $ such that 
		\begin{equation}\label{eq:a500a}
			\gamma\left(\frac m2-1,\frac{2\pi l}{N^2}\right)<\frac{1-p}2\ \Gamma\left(\frac m2-1\right).
		\end{equation}
		\item\label{cor:a079:ii} For every integer $ N\geq N^{(p)}_{m,l} $, we have
		\begin{equation}\label{eq:a501a}
			\frac{\norm{P_{\Gamma(N)_\infty\backslash\Gamma(N),\rho_m}f_{\frac lN}}_{L_{\rho_m,\Gamma(N)}^1(\calH,\C)}}{\norm{f_{\frac lN}}_{L_{\rho_m,\Gamma(N)_\infty}^1(\calH,\C)}}>p. 
		\end{equation}
	\end{enumerate}
\end{corollary}

\begin{proof}
	Since $ \gamma\left(\frac m2-1,\frac{2\pi l}{N^2}\right) $ is a non-increasing function of $ N\in\Z_{>0} $ and tends to $ 0 $ as $ N $ tends to infinity, \ref{cor:a079:i} holds, and every integer $ N\geq N^{(p)}_{m,l} $ satisfies the inequality \eqref{eq:a500a}, which is equivalent to the right-hand side of \eqref{eq:a066} being strictly greater than $ p $. Thus, \eqref{eq:a066} implies \ref{cor:a079:ii}.
\end{proof}

\begin{table}[h!]
	\caption{Values of $ N^{(p)}_{m,l} $ for $ m\in\left\{3,4,\ldots,12\right\} $, $ l\in\left\{1,2,3,4,5\right\} $, and $ p\in\left\{0,0.5,0.9\right\} $}\label{table:a103}
	\centering\small
	\begin{tabular}{ccccccccccccccccccc}
		\toprule
		&& \multicolumn{5}{c}{$ p=0 $} && \multicolumn{5}{c}{$ p=0.5 $} && \multicolumn{5}{c}{$ p=0.9 $} \\
		\cmidrule(rl){3-7} \cmidrule(rl){9-13} \cmidrule(rl){15-19}
		\multicolumn{1}{c}{$ m $} && \multicolumn{5}{c}{$ l $} && \multicolumn{5}{c}{$ l $} && \multicolumn{5}{c}{$ l $} \\
		\cmidrule(rl){3-7} \cmidrule(rl){9-13} \cmidrule(rl){15-19}     
		&& 1 & 2 & 3 & 4 & 5 && 1 & 2 & 3 & 4 & 5 && 1 & 2 & 3 & 4 & 5\\  
		\midrule
		3 && 6 & 8 & 10 & 11 & 12 && 12 & 16 & 20 & 23 & 25 && 57 & 80 & 98 & 114 & 127 \\ 
		4 && 4 & 5 & 6 & 7 & 7 && 5 & 7 & 9 & 10 & 11 && 12 & 16 & 20 & 23 & 25 \\
		5 && 3 & 4 & 4 & 5 & 6 && 4 & 5 & 6 & 7 & 8 && 6 & 9 & 11 & 12 & 14 \\
		6 && 2 & 3 & 4 & 4 & 5 && 3 & 4 & 5 & 6 & 6 && 5 & 6 & 8 & 9 & 10 \\
		7 && 3 & 3 & 3 & 4 & 4 && 3 & 4 & 4 & 5 & 5 && 4 & 5 & 6 & 7 & 8 \\
		8 && 2 & 3 & 3 & 4 & 4 && 2 & 3 & 4 & 4 & 5 && 3 & 4 & 5 & 6 & 7 \\
		9 && 3 & 3 & 3 & 3 & 4 && 3 & 3 & 3 & 4 & 4 && 3 & 4 & 5 & 5 & 6 \\
		10 && 2 & 2 & 3 & 3 & 3 && 2 & 3 & 3 & 4 & 4 && 3 & 4 & 4 & 5 & 5 \\
		11 && 3 & 3 & 3 & 3 & 3 && 3 & 3 & 3 & 3 & 4 && 3 & 3 & 4 & 4 & 5 \\
		12 && 2 & 2 & 3 & 3 & 3 && 2 & 2 & 3 & 3 & 4 && 2 & 3 & 4 & 4 & 4\\ 
		\bottomrule
	\end{tabular}
\end{table}

\begin{remark}
	In the case when $ p=0 $, the inequality \eqref{eq:a501a} implies that the cusp form $ P_{\Gamma(N)_\infty\backslash\Gamma(N),\rho_m}f_{\frac lN} $ does not vanish identically for all integers $ N\geq N^{(0)}_{m,l} $. This non-vanishing result was established in \cite{muic11} as an application of Mui\'c's integral non-vanishing criterion for Poincar\'e series.
\end{remark}

The values of integers $ N^{(p)}_{m,l} $ for $ p\in\left\{0,0.5,0.9\right\} $, $ m\in\left\{3,4,\ldots,12\right\} $, and $ l\in\left\{1,2,3,4,5\right\} $ are given in Table \ref{table:a103}. We computed these values using Wolfram Mathematica 14.3 \cite{wolfram25}; the code can be found in \cite{zunar26}.
 	
\bibliographystyle{amsplain}
\linespread{.96}

\end{document}